\documentclass[11pt,reqno]{amsart}
\usepackage[letterpaper,textwidth=6.06in,textheight=9.02in,centering]{geometry}
\usepackage{amsmath,amssymb,mathtools}
\usepackage{microtype}
\usepackage{tikz}
\usetikzlibrary{arrows.meta,calc}
\usepackage[hidelinks,bookmarksnumbered]{hyperref}
\hypersetup{pdftitle={Doyle's conjecture on locally univalent circle packings},
  pdfsubject={Circle packing rigidity on the hexagonal lattice},
  pdfkeywords={Doyle spiral, circle packing, hexagonal lattice, discrete potential theory}}
\newtheorem{theorem}{Theorem}[section]
\newtheorem{proposition}[theorem]{Proposition}

\newtheorem{lemma}[theorem]{Lemma}
\theoremstyle{remark}
\numberwithin{equation}{section}
\newcommand{\C}{\mathbb C}
\newcommand{\Z}{\mathbb Z}
\newcommand{\R}{\mathbb R}
\newcommand{\D}{\mathcal D}
\newcommand{\M}{\mathcal M}
\newcommand{\T}{\mathcal T}
\newcommand{\rot}{\mathcal R}
\newcommand{\J}{\mathcal J}
\newcommand{\en}{\mathcal E}
\newcommand{\dd}{\,\mathrm d}
\newcommand{\ii}{\mathrm i}
\newcommand{\e}{\mathrm e}
\newcommand{\midpt}[2]{[#1,#2]}
\newcommand{\sect}[1]{Section~\ref{#1}}
\newcommand{\paperdoi}[1]{\href{https://doi.org/#1}{\texttt{#1}}}
\DeclareMathOperator{\sech}{sech}
\DeclareMathOperator{\dist}{dist}
\allowdisplaybreaks[1]
\title[Doyle's conjecture on circle packings]{Proof of Doyle's conjecture on circle packings}

\author{Bobo Hua}
\address{School of Mathematical Sciences, LMNS, Fudan University,
Shanghai 200433, China}
\email{bobohua@fudan.edu.cn}
\author{Puchun Zhou}
\address{Mathematical Institute, University of Oxford,
Oxford OX2 6GG, United Kingdom}
\email{puchun.zhou@maths.ox.ac.uk}

\date{}

\begin{document}
\begin{abstract}
We prove Doyle’s conjecture, one of the earliest open questions in circle packing: every locally univalent Euclidean circle packing of the infinite hexagonal triangulation is regular or a Doyle spiral.

\end{abstract}
\maketitle
\small
\tableofcontents
\section{Introduction}\label{sec:intro}
A circle packing is a configuration of circles with prescribed tangencies. The modern theory of circle packings was rediscoverd by Thurston \cite{thurston1980geometry}, who proposed using circle packings to approximate Riemann maps \cite{Rodin_Sullivan,MR1395721,MR1638772}. Providing a natural bridge between combinatorics and geometry, circle packings have found extensive applications in graph theory, discrete geometry, topology, and probability theory, see \cite{MR1207210,MR1419007,spielman1996disk,MR1438463,lovasz1999geometric,MR1781842,MR3010812,MR3970273}.
\begin{figure}[htbp]
\centering
\begin{tikzpicture}
\definecolor{C0}{HTML}{D94141}
\definecolor{C1}{HTML}{EB7835}
\definecolor{C2}{HTML}{E9B949}
\definecolor{C3}{HTML}{A8BF55}
\definecolor{C4}{HTML}{56A878}
\definecolor{C5}{HTML}{429FAD}
\definecolor{C6}{HTML}{4779C2}
\definecolor{C7}{HTML}{6552B8}
\definecolor{C8}{HTML}{A54A91}
    \def\tau{0.083286949603}
    \def\alphaA{13.4302934052}
    \def\alphaB{42.9845096456}
    \def\kap{0.374444789929}

    \def\R{3.4}
    \def\rotation{15}

    \foreach \j in {0,...,8} {

        \pgfmathtruncatemacro{\imax}{-ceil(2*\j/9)}

        \foreach \i in {-9,...,\imax} {

            \pgfmathsetmacro{\rho}{
                \R*exp(\tau*(9*\i+2*\j))
            }

            \pgfmathsetmacro{\ang}{
                \i*\alphaA+\j*\alphaB+\rotation
            }

            \pgfmathsetmacro{\rad}{\kap*\rho}

            \fill[C\j]
                (\ang:\rho)
                circle[radius=\rad cm];
        }
    }
\end{tikzpicture}
\caption{An example of a Doyle spiral}
\label{fig:doyle}
\end{figure}
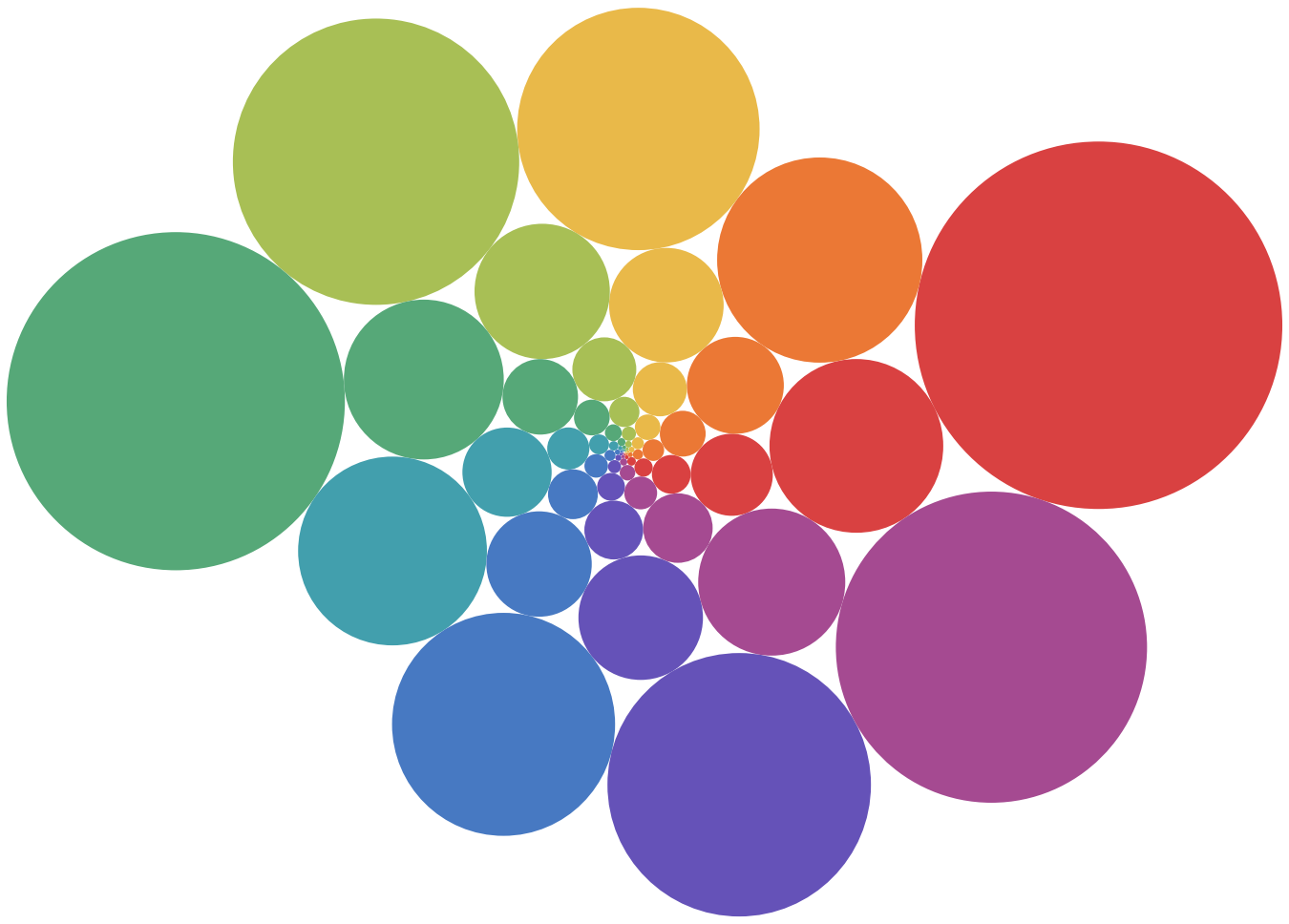
A fundamental problem in the theory of circle packings is to understand to what extent the combinatorics of a packing determines its geometry. A particularly interesting case arises from the infinite hexagonal triangulation, where every vertex has the same combinatorial neighborhood. It is natural to ask whether this combinatorial regularity is reflected in the local geometry of the packing.

A \emph{flower} consists of a central circle and its cyclically
ordered neighbors, called \emph{petals}. Around a unit circle, six
petals of successive radii, for $x,y>0$,
\begin{equation}\label{eq:flower-list}
                 x,\quad y,\quad y/x,\quad 1/x,\quad 1/y,\quad x/y
\end{equation}
close up after one turn when consecutive petals are tangent.
Peter Doyle observed that this
local construction extends to the whole hexagonal triangulation.
Every flower in the resulting packing has the same ordered list
of radii after rescaling. Doyle asked whether local univalence alone
forces this repetition. The question is recorded as Open
Question~14.9 in Stephenson's book~\cite{Stephenson_intro}, {known as Doyle's conjecture, which is one of the earliest questions in circle packing according to \cite[p.397]{MR2963949},
see also \cite{circlepattern_square,bobenko1}.}

On $\mathbb{C},$ write \begin{equation}\label{eq:abc}a=1, b=\exp(\pi\ii/3),\ \mathrm{and}\ c=b-a.\end{equation} Let $\T$ be the
triangulation with vertex set $\Lambda=\Z a+\Z b$ and edges joining
vertices at unit distance. A Euclidean circle packing of $\T$ assigns
a circle of positive finite radius to each vertex. Adjacent circles
are externally tangent, and each positively oriented face gives a
positively oriented triangle of centers. The packing is \emph{locally
univalent} if the six triangles incident to each vertex have pairwise
disjoint interiors. The circles are indexed by the abstract
triangulation. Nonadjacent disks may overlap, even among the petals
of the same flower.

\begin{theorem}[Doyle's conjecture]\label{thm:main}
Let $r_{m,n}$ be the radius at $ma+nb$ in a locally univalent
Euclidean circle packing of $\T$. There exist $r_*>0$ and
$\alpha,\beta\in\R$ such that
\begin{equation}\label{eq:answer}
                  r_{m,n}=r_*\exp(\alpha m+\beta n),
                  \qquad (m,n)\in\Z^2.
\end{equation}
Conversely, every such radius function gives a locally univalent
packing, unique up to an orientation-preserving Euclidean isometry
for the prescribed radii.
\end{theorem}

Formula~\eqref{eq:answer} gives the six ratios in
\eqref{eq:flower-list} in the directions $a,b,c,-a,-b,-c$, with
$x=\e^\alpha$ and $y=\e^\beta$, at every vertex.
The parameters $\alpha=\beta=0$ give the regular packing. We refer
to the other packings in \eqref{eq:answer} as \emph{Doyle spirals}, see Figure~\ref{fig:doyle}.
Thus two arbitrary positive ratios at one vertex, in directions
$a$ and $b$, determine the labelled packing up to direct similarity.

\subsection{Rigidity and radius ratios}
Rodin and Sullivan~\cite{Rodin_Sullivan} used rigidity of the regular hexagonal
packing in their proof of convergence to the Riemann mapping.
For the infinite triangulation $\T$,
global univalence, meaning that distinct indexed disks have
disjoint interiors, forces all radii to agree. Schramm~\cite{Schramm_oded}
proved rigidity for a much wider class of infinite univalent packings
under a countability condition on the complement of the carrier.
He~\cite{He} developed a potential-theoretic approach to rigidity
for locally finite disk patterns, using extremal length and
recurrence of electrical networks.

In Doyle's problem the surface of center triangles need only
develop locally injectively into the plane. Even a single flower
may then have overlapping petals, so
the usual argument for the Ring Lemma does not supply a uniform
bound on adjacent radii. In fact, taking $x$ arbitrarily small in
\eqref{eq:flower-list} rules out a bound depending only on the
degree.

A lower bound in a single direction suffices for rigidity. Put $u=\log r$. For a unit lattice vector $d$, set
\[
                     h_d(v)=u(v+d)-u(v).
\]
Hua and Zhou proved that $h_d$ is harmonic for positive symmetric
conductances bounded above by an absolute constant
\cite[Lemma~3.5]{Doyle_spirals}. Recurrence then gives rigidity if $h_d$ is
bounded below for one fixed direction
\cite[Theorem~1.6]{Doyle_spirals}. Equivalently, it suffices to have a uniform
positive lower bound for the radius ratio in that direction.
The rigidity was also proved when the developing map is a universal
covering of the punctured plane and the visual angles of the circles
at the puncture are uniformly bounded away from $\pi$
\cite[Theorem~1.17]{Doyle_spirals}. For another proof of the latter result
due to Nie, see \cite[Remark~1.19]{Doyle_spirals}.

Without a one-sided bound, recurrence alone gives no conclusion.
For instance, a coordinate function is a nonconstant harmonic function
on the triangular lattice with unit conductances. In the packing
problem the conductances depend on the radii. We use this dependence
to control the current of $h_d$ even when $h_d$ is unbounded in
both directions.

Spiral arrangements of tangent circles have antecedents in
van Iterson's work on phyllotaxis in 1907 \cite{doyl_study2}. In the modern theory, Callahan and
Rodin~\cite{Rodin93} showed that hexagonal packing immersions give
regularly exhaustible surfaces, bringing the problem into the
setting of Ahlfors' covering surface theory. Beardon, Dubejko and
Stephenson~\cite{Stephenson_D} studied the parametrization of spiral packings
and established the classification in the \emph{coherent} case,
where two disks either coincide or have disjoint interiors.
Bobenko and Hoffmann~\cite{bobenko1} characterized Doyle spirals in terms
of cross-ratios and obtained the classification for entire
conformally symmetric packings. Stephenson~\cite[Sec.~6.4]{Stephenson2025}
described the constancy of discrete Schwarzians in the three
edge directions of a Doyle spiral.

The spirals are discrete analogues of the exponential map.
For example, each lattice translation acts on the developed
packing by a similarity, and for a nonconstant radius function
these similarities have a common fixed point. 
In the related
problem of orthogonal circle patterns on the square grid,
Schramm~\cite{circlepattern_square} constructed entire patterns outside the
exponential family. 
By contrast, Doyle’s conjecture holds for the infinite hexagonal triangulation, reflecting the special role of its combinatorial structure.

\subsection{Outline of the proof of Theorem~\ref{thm:main}}
We work on the abstract triangulation throughout. On the graph of
edge midpoints we integrate the deviations of the face angles from
$\pi/3$ to obtain a real harmonic function $\psi,$ see \eqref{eq:psi}. For any unit
lattice vector $d$ its increment
\[
                H_d(x)=\psi(x+d)-\psi(x)
\]
lies strictly between $-\pi$ and $\pi,$ see Lemma~\ref{lem:medial}. Let $\rot$ denote
counterclockwise rotation by $\pi/3$. The main step in the proof is
the following implication, valid under the assumption that $u$ is
not affine.
\begin{equation}\label{eq:intro-direction}
 \begin{gathered}
 H_d(x)>0\ \text{for some midpoint }x\\
 \Longrightarrow\quad
 \text{there is an }\varepsilon\in\{-1,1\}\text{ such that}\\
 \psi(y+\varepsilon n\rot d)=\varepsilon\pi n+O_y(1)
                 \quad\text{for every fixed midpoint }y .
 \end{gathered}
\end{equation}
For the sign supplied by \eqref{eq:intro-direction} we also have
$H_{\rot d}(y+\varepsilon n\rot d)\to\pi$. This gives the positive increment needed to repeat the
argument with $d$ replaced by $\rot d$. We describe the first
rotation, from $a$ to $b$.

Orient the current of $h_a$ towards increasing $h_a$, which we
call height. Its stream function $Z$ assigns a value to each face, see Lemma~\ref{lem:stream}.
The angle increment $H_a$ fixes the additive constant in $Z$.
Replacing $Z$ by $(Z-\lambda)_+$ for a suitable $\lambda>0$
preserves conservation of current. The choice of level enters twice.

First, at large heights, edges transverse to $b$ that carry
truncated current have exponentially small conductance whenever
the height change is at most $\lambda/2,$ see Lemma~\ref{lem:transverse}. An active path from a fixed vertex that stays below
$64\log R$ can make only $O(\log R)$ larger jumps. If a fixed
fraction of the flow reached distance $R$ below this height,
the cutset estimate in \sect{sec:large} would force a positive
fraction to reach height $\eta\log R$ by distance $\sqrt R$,
for some $\eta>0$. The transverse conductance bound would then
confine most of this flow beyond that first crossing to a strip of width
$O(R/(\log R)^2)$. The energy required to cross the strip grows
at least as $(\log R)^2$, whereas the height bound allows only
$O(\log R)$.

This yields an edge at height at least $64\log R$ carrying
current at least $c_0 R^{-2}$ for some $c_0>0$. At such heights the angle
sums in two adjacent flowers bound the current lost to turns,
even across arbitrarily large jumps. The losses along the straight
continuation sum to less than half the initial lower bound.
The resulting ray is parallel to $b$ or $c$, see Section \ref{sec:straight}.

Here the positive level enters again. On a ray parallel to $c$,
the increments $H_c$ would tend to $\pi$, forcing the stream
function on both sides of the ray eventually below $\lambda$.
The truncated current would vanish. This leaves the direction
parallel to $b$ and gives \eqref{eq:intro-direction}.
All six rotations use the same potential $\psi$. Comparing its
values at the corners of large lattice hexagons shows that either
$\psi$ or $-\psi$ tends uniformly to $+\infty$ at infinity,
contradicting the minimum principle of harmonic functions, see Section \ref{sec:extreme}.


\section{Flat radius functions and the angle potential}\label{sec:geometry}

Write $\D=\{\pm a,\pm b,\pm c\}$ for the unit directions, see \eqref{eq:abc}. We order
each face $f=(i,j,k)$ counterclockwise. All incidences and graph
distances refer to the original lattice $\T.$

\subsection{The angle equations}
Given $r\colon\Lambda\to(0,\infty)$, give each edge $ij$ length
$r_i+r_j$. All triangle inequalities are strict. Denote the angle
at $i$ in $f$ by $\theta_i^f$ and the inradius of $f$ by $\rho_f$.
Heron's formula and the right triangle at a point of tangency give
\begin{equation}\label{eq:angles}
 \rho_f^2=\frac{r_i r_j r_k}{r_i+r_j+r_k},\qquad
 \tan\frac{\theta_i^f}{2}=\frac{\rho_f}{r_i},\qquad
 \sin^2\frac{\theta_i^f}{2}=
       \frac{r_jr_k}{(r_i+r_j)(r_i+r_k)}.
\end{equation}
We call $r$ \emph{flat} if
\begin{equation}\label{eq:flat}
                  \sum_{f\ni i}\theta_i^f=2\pi,
                         \qquad \forall \ i\in\Lambda.
\end{equation}

A locally univalent packing has a flat radius function. Indeed, the
six positive angles give an integral number of turns, and disjoint
triangle interiors allow only one. Conversely, glue the Euclidean
triangles of a flat radius function along their common edges. The
result is a flat surface without cone points, homeomorphic to the
plane. It admits an orientation-preserving developing map to $\C$,
unique up to a direct isometry. One can construct the map by placing
a single face and continuing across edges. Continuation around a
vertex has trivial holonomy by \eqref{eq:flat}, and the boundaries
of the dual faces generate all finite closed walks up to homotopy.
The sectors at each vertex occur in order and fill one turn, so
their interiors are disjoint. Circles about the developed vertices
with the prescribed radii give the required packing. This argument
requires neither metric completeness nor injectivity of the
developing map on the whole surface.

If $u=\log r$ is affine, translations preserve angles. At each
vertex the angles of $\{0,a,b\}$ and $\{a,b,a+b\}$, the two face
types up to translation, occur once each. This proves \eqref{eq:flat}, and henceforth $r$ is flat. The following lemma was contained in the {proof of \cite[Theorem~3.4]{Doyle_spirals}.}

\begin{lemma}\label{lem:one}
If $h_d$ is constant for some $d\in\D$, then $u$
is affine.
\end{lemma}
\begin{proof}
After rotation take $d=a$ and write $u(ma+nb)=sm+f_n$.
For a fixed $n$ choose the affine function agreeing with $u$ on
rows $n-1$ and $n$. Its exponential is flat. In the flower of a
vertex on row $n$, the only radii that might differ from the affine
comparison are those of the two petals on row $n+1$. Both are
multiplied by the same factor $\exp(f_{n+1}-2f_n+f_{n-1})$.
By \eqref{eq:angles} each central angle incident to either of these
petals is strictly increasing in that factor. Equation~\eqref{eq:flat}
forces the factor to equal one. Hence $f_{n+1}-f_n=f_n-f_{n-1}$ for every $n$, so $f_n$ is
affine in $n$.
\end{proof}

\subsection{A real potential on the medial graph}
Denote the midpoint of an edge $ij$ by $\midpt{i}{j}$. The medial
graph $\M$ is obtained by joining the three midpoints in each face.
We use $\M$ also for its vertex set. For $f=(i,j,k)$ prescribe
\begin{equation}\label{eq:psi}
       \psi(\midpt{i}{k})-\psi(\midpt{i}{j})
                       =\theta_i^f-\frac{\pi}{3}.
\end{equation}
The step on the left turns counterclockwise about $i$. The sum of
these increments around any triangular face of $\M$ vanishes by
the triangle angle sum. The sum around any hexagonal face vanishes
by \eqref{eq:flat}. Since the faces tile the plane, the increments
integrate to a real function $\psi$ unique up to an additive
constant. In particular, \eqref{eq:psi} is an equality in $\R$,
without reduction modulo $2\pi$.

\begin{lemma}\label{lem:medial}
The function $\psi$ is harmonic for positive symmetric conductances
on $\M$. For every $d\in\D$ and $x\in\M$,
\begin{equation}\label{eq:lip}
                 -\pi<H_d(x)=\psi(x+d)-\psi(x)<\pi .
\end{equation}
If $H_d$ vanishes identically, then $u$ is affine.
\end{lemma}
\begin{proof}
Set $F_0(s)=2\arctan(\e^s)$, $s_{if}=\log\rho_f-u_i$ and
$s_*=-\frac12\log 3$. Thus $F_0(s_{if})=\theta_i^f$ and
$F_0(s_*)=\pi/3$. We choose weights that turn each angle deviation into
$s_{if}-s_*$. The dependence on the face then cancels when we
subtract the contributions at its two corners along an edge.
For the medial edge at $(i,f)$ take
\[
       \omega_{if}=
       \frac{s_{if}-s_*}{F_0(s_{if})-F_0(s_*)},
\]
with the continuous value $1/F_0'(s_*)$ at equality. This weight
is strictly positive. At $\midpt{i}{j}$, let $f$ and $g$ be the
faces on the left and right of $i\to j$. The sum of the four
weighted outgoing differences is
\[
        (s_{if}-s_{jf})-(s_{ig}-s_{jg})=0,
\]
since both parentheses equal $u_j-u_i$.

If the edge with midpoint $x$ is parallel to $d$, the path from
$x$ to $x+d$ along half a medial hexagon gives, up to sign, the
sum of three consecutive angles minus $\pi$. Both this triple and
its complement have positive sum. If the edge is transverse to $d$,
the two midpoints can be joined by two medial edges, one traversed
in the positive and one in the negative corner orientation. The
increment is a difference of two angles in $(0,\pi)$.
This proves \eqref{eq:lip}.

Finally, $H_d\equiv0$ implies by \eqref{eq:psi} that corresponding
angles agree under translation by $d$. By the half-angle identity
in \eqref{eq:angles}, the ratio $r_i/r_j$ is determined by the
angles at $i$ and $j$ of any incident face, since
$r_i/r_j=\tan(\theta_j^f/2)/\tan(\theta_i^f/2)$. Hence $h_d(i)=h_d(j)$
on every edge. The result follows from Lemma~\ref{lem:one}.
\end{proof}

\subsection{Three increments}
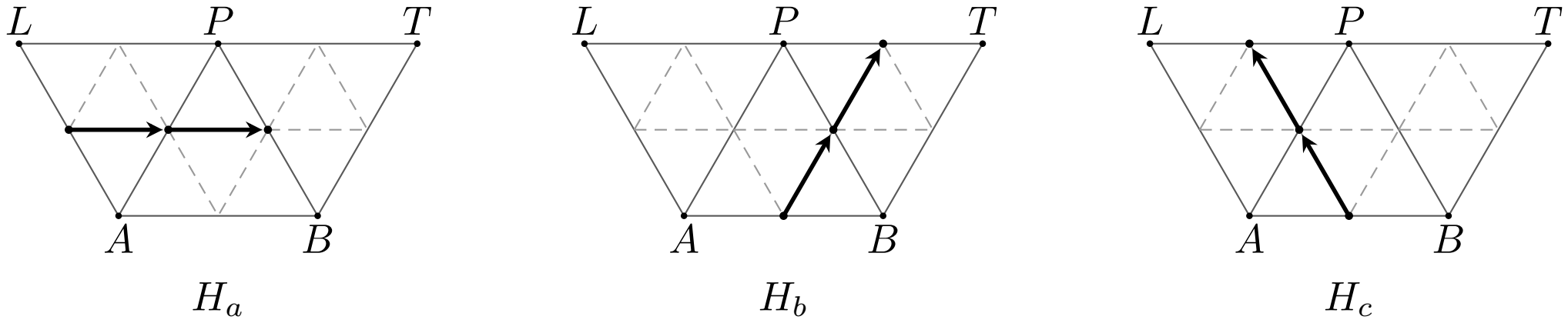
\begin{figure}[tb]
\centering
\begin{tikzpicture}[x=1.71cm,y=1.71cm,every node/.style={font=\small},
  medialarrow/.style={line width=1.05pt,-{Stealth[length=4pt,width=4pt]},shorten >=1.4pt}]
\foreach \offset/\aone/\atwo/\athree/\lab in
  {0/AL/AP/BP/a,2.84/AB/BP/PT/b,5.68/AB/AP/LP/c}{
 \begin{scope}[shift={(\offset,0)}]
  \coordinate (A) at (0,0); \coordinate (B) at (1,0);
  \coordinate (P) at (.5,{sqrt(3)/2});
  \coordinate (L) at (-.5,{sqrt(3)/2});
  \coordinate (T) at (1.5,{sqrt(3)/2});
  \draw[black!65] (L)--(A)--(B)--(T)--(P)--cycle (A)--(P)--(B);
  \foreach \i/\j in {A/L,A/B,A/P,B/P,L/P,P/T,B/T}
     {\coordinate (\i\j) at ($(\i)!.5!(\j)$);}
  \draw[black!40,densely dashed] (AL)--(LP)--(AP)--cycle
           (AP)--(AB)--(BP)--cycle (BP)--(PT)--(BT)--cycle;
  \foreach \i in {A,B,P,L,T} {\fill (\i) circle (.8pt);}
  \foreach \i in {L,P,T} {\node[above,inner sep=2pt] at (\i) {$\i$};}
  \foreach \i in {A,B} {\node[below,inner sep=2pt] at (\i) {$\i$};}
  \draw[medialarrow] (\aone)--(\atwo);
  \draw[medialarrow] (\atwo)--(\athree);
  \foreach \i in {\aone,\atwo,\athree} {\fill (\i) circle (1pt);}
  \node at (.5,-.42) {$H_{\lab}$};
 \end{scope}}
\end{tikzpicture}
\caption{Oriented medial paths for \eqref{eq:Ha}--\eqref{eq:Hc}.
The diagrams show lattice incidences. The angles in the formulas
are those of the Euclidean center triangles.}\label{fig:paths}
\end{figure}

We record the signs of the increments that will be used below.
For $A\in\Lambda$ let
\begin{equation}\label{eq:labels}
 B=A+a,\quad L=A+c,\quad P=A+b=L+a,\quad T=P+a .
\end{equation}
Write $F=\{A,B,P\}$, $G=\{A,L,P\}$ and $D=\{B,P,T\}$.
Summing \eqref{eq:psi} along the three two-step paths in
Figure~\ref{fig:paths} gives
\begin{align}
 H_a(\midpt{A}{L})&=\theta_P^F-\theta_A^G,\label{eq:Ha}\\
 H_b(\midpt{A}{B})&=\theta_P^D-\theta_B^F,\label{eq:Hb}\\
 H_c(\midpt{A}{B})&=\theta_A^F-\theta_P^G.\label{eq:Hc}
\end{align}
For instance, the first path goes through $\midpt{A}{P}$.
Its steps contribute $\pi/3-\theta_A^G$ and
$\theta_P^F-\pi/3$, respectively.

\section{Translation currents and a stream function}\label{sec:currents}

Fix the translation $a$ and abbreviate $h=h_a$, $H=H_a$. We first
recall the harmonicity calculation in ~\cite[Lemma~3.5]{Doyle_spirals}.
Keeping track of the contribution of each face will allow us to
relate the current to the potential of \sect{sec:geometry}.

\subsection{An estimate independent of the size of the jump}
Use the interpolation $r_i(t)=\exp(u_i+t h_i)$, $0\le t\le1$.
For $i\ne j$ in a face $f$, logarithmic differentiation of the
last identity in \eqref{eq:angles} gives
\[
 \cot(\theta_i^f/2)\,\partial_{u_j}\theta_i^f
      =\frac{r_i}{r_i+r_j},\qquad
 \partial_{u_j}\theta_i^f=\frac{\rho_f}{r_i+r_j}.
\]
The three partial derivatives sum to zero by scale invariance.
For each oriented edge $ij$ put
\begin{align}
 C_{ij}^f&=\int_0^1\frac{\rho_f(t)}{r_i(t)+r_j(t)}\dd t,
 &j_{ij}^f&=C_{ij}^f(h_j-h_i),\nonumber\\
 C_{ij}&=\sum_{f\supset ij}C_{ij}^f,
 &J_{ij}&=C_{ij}(h_j-h_i).\label{eq:J}
\end{align}
Here $\rho_f(t)$ is the inradius at time $t$. We orient positive
current towards \emph{increasing} $h$. Along the interpolation, scale invariance eliminates the
diagonal derivative and gives
\[
 \frac{\dd}{\dd t}\theta_i^f(t)
 =\sum_{\ell\in f\setminus\{i\}}
 \frac{\rho_f(t)}{r_i(t)+r_\ell(t)}(h_\ell-h_i).
\]
Integration from $0$ to $1$ gives
\begin{equation}\label{eq:corner}
 \theta_{i+a}^{f+a}-\theta_i^f=j_{ij}^f+j_{ik}^f
                   \qquad(f=\{i,j,k\}).
\end{equation}
Summing over the flower at $i$ yields $\sum_{j\sim i}J_{ij}=0$.
Only the endpoints of the interpolation need be flat.

For an ordered edge $ij$ let
\[
    s_0=u_j-u_i,\qquad s_1=u_{j+a}-u_{i+a},\qquad
    s(t)=(1-t)s_0+ts_1 .
\]
Then $s_1-s_0=h_j-h_i$. Since $\rho_f(t)\le\sqrt{r_i(t)r_j(t)}$
for either incident face, the sum of the two integrands in
$C_{ij}$ is bounded by
\[
 \frac{2\sqrt{r_i(t)r_j(t)}}{r_i(t)+r_j(t)}
 =\sech(s(t)/2).
\]
Multiplication by $|s_1-s_0|$ absorbs the change of variable
from $t$ to $s$, giving
\begin{equation}\label{eq:integral}
  0<C_{ij}\le\int_0^1\sech\big(s(t)/2\big)\dd t\le1,\qquad
  |J_{ij}|\le\left|\int_{s_0}^{s_1}\sech(s/2)\dd s\right|.
\end{equation}
In particular, if $s_0,s_1$ both belong to $[M,\infty)$ or both
belong to $(-\infty,-M]$, where $M>0$, then
\begin{equation}\label{eq:tail}
               C_{ij}\le 2\e^{-M/2},\qquad
               |J_{ij}|\le 4\e^{-M/2}.
\end{equation}
The second bound follows by integrating $2\e^{-|s|/2}$ over the
whole corresponding half-line. It remains useful even when
$|h_j-h_i|$ is arbitrarily large.

\subsection{Normalizing and truncating the stream function}
A divergence-free current on a plane triangulation admits a stream
function on the faces, determined up to an additive constant. Here
the angle potential specifies this constant. This normalization
will matter when we distinguish the directions $b$ and $c$.

\begin{lemma}\label{lem:stream}
For a counterclockwise face $f=(i,j,k)$ the number
\begin{equation}\label{eq:Z}
                   Z(f)=H(\midpt{i}{j})+j_{ij}^f
\end{equation}
is independent of the cyclic ordering. If $f_L,f_R$ are the faces to
the left and right of $i\to j$, respectively, then
\begin{equation}\label{eq:sandwich}
 Z(f_L)-Z(f_R)=J_{ij},\qquad
 \min\{Z(f_L),Z(f_R)\}\le H(\midpt{i}{j})\le\max\{Z(f_L),Z(f_R)\}.
\end{equation}
\end{lemma}
\begin{proof}
By \eqref{eq:psi} and \eqref{eq:corner},
\[
 H(\midpt{j}{k})-H(\midpt{i}{j})
   =-\big(\theta_{j+a}^{f+a}-\theta_j^f\big)=j_{ij}^f-j_{jk}^f.
\]
This gives cyclic invariance. The two face values are
$H(\midpt{i}{j})+j_{ij}^{f_L}$ and $H(\midpt{i}{j})-j_{ij}^{f_R}$.
The two single-face currents have the same sign, proving both
assertions.
\end{proof}

For the rest of this section and the next two sections assume
\begin{equation}\label{eq:hyp}
             u\text{ is not affine},\qquad
             H_a(x_*)>0\text{ for some }x_*\in\M .
\end{equation}
In particular $h$ is nonconstant by Lemma~\ref{lem:one}, so $Z$ is
nonconstant. Fix $0<\lambda<H_a(x_*)$. By \eqref{eq:sandwich}, $Z$
exceeds $\lambda$ on some face. Put
\begin{equation}\label{eq:clipped}
       Z_\lambda(f)=\max\{Z(f)-\lambda,0\},\qquad
       \J_{ij}=Z_\lambda(f_L)-Z_\lambda(f_R).
\end{equation}
Choose a face with $Z>\lambda$ and a second face with a
different value of $Z$. Their values remain distinct after truncation. Thus $Z_\lambda$
is nonconstant and some pair of adjacent faces has distinct
values. The current $\J$ is therefore nonzero. Its divergence
vanishes because the face differences telescope around each vertex. Call an
oriented edge \emph{active} if $\J_{ij}>0$. Since the truncation is
nondecreasing and $1$-Lipschitz, every active edge satisfies
\begin{equation}\label{eq:active}
                   0<\J_{ij}\le J_{ij}=C_{ij}(h_j-h_i).
\end{equation}
In particular, active paths strictly increase in $h$. We refer to
$h(v)$ as the height of $v$.

\begin{lemma}[Transverse conductance]\label{lem:transverse}
There is a $t_0=t_0(\lambda)$ with the following property.
Suppose an active edge $ij$ is not parallel to $b$, and
\[
                 \min\{h_i,h_j\}\ge t\ge t_0,\qquad
                 |h_j-h_i|\le\lambda/2 .
\]
Then $C_{ij}\le 2\e^{-t/4}$.
\end{lemma}
\begin{proof}
We may order the endpoints by lattice direction, regardless of
the direction of positive current. On an edge $(A,A+a)$ we have
$s_0=h_A$ and $s_1=h_{A+a}$, so \eqref{eq:tail} applies.

The remaining edges have the form $(A,L)$ of \eqref{eq:labels}.
Activity implies that the larger face value exceeds $\lambda$.
By \eqref{eq:integral} the two face values differ by
at most $|J_{AL}|\le\lambda/2$. Equations~\eqref{eq:sandwich}
and \eqref{eq:Ha} imply
\[
       \lambda/2<H(\midpt{A}{L})\le\theta_P^F
                 \le 2\arctan\sqrt{r_A/r_P}.
\]
Indeed, $$\tan^2(\theta_P^F/2)=r_A r_B/[r_P(r_A+r_B+r_P)]\le r_A/r_P.$$
Since $P=L+a$, we obtain
\[
 s_0=\log(r_L/r_A)=\log(r_P/r_A)-h_L
              \le 2\log\cot(\lambda/4)-t .
\]
Also $|s_1-s_0|\le\lambda/2$. Thus, $s_0,s_1\le-t/2$ for all
sufficiently large $t$, and \eqref{eq:tail} proves the claim.
\end{proof}

\section{Transport to large heights}\label{sec:large}

To apply the angle estimates in \sect{sec:straight}, we need
a lower bound for the current on an edge whose initial vertex is
already high. We obtain both bounds by following a fixed mass of
the truncated current $\J$ out to distance $R$.

Fix an active edge ending at $o$, and denote its truncated current
by $I>0$. Let $B_R$ and $S_R$ be the ball and sphere about $o$ in
the original graph distance. In the coordinates $v-o=ma+nb$,
\begin{equation}\label{eq:dist}
 \dist(o,v)=\max\{|m|,|n|,|m+n|\},\qquad |B_R|=1+3R(R+1).
\end{equation}
Indeed, each of the three coordinates in the maximum changes by
at most one per step. When $m,n$ have opposite signs one can
first take $\min\{|m|,|n|\}$ steps parallel to $c$ and then use a
single remaining direction. For like signs, steps parallel to
$a$ and $b$ suffice. In particular $|S_R|=6R$ for $R\ge1$.

\begin{proposition}\label{prop:high}
For every $A_0>0$ and every sufficiently large integer $R$ there
is an active edge $v_0\to v_1$ with
\begin{equation}\label{eq:seed}
 v_0\in B_R,\qquad h(v_0)\ge A_0\log R,\qquad
                 \J_{v_0v_1}\ge c_0 R^{-2},
\end{equation}
where $c_0>0$ depends only on $I$. The endpoint $v_1$ may lie
outside $B_R$.
\end{proposition}

\subsection{Finite paths and their energy}
For each $R$ send mass $I$ from $o$ along active edges, stopping at
the first visit to $S_R$. At every vertex the total positive
outgoing $\J$ equals the total positive incoming $\J$. Thus there
is capacity for the initial mass at $o$, and for all the mass
subsequently received at each other interior vertex. More explicitly,
process the vertices in increasing order of $h$, breaking ties
arbitrarily. Split the received mass among outgoing active edges
without exceeding their capacities $\J_{ij}$. Since the graph is
finite and the active orientation is acyclic, all the mass reaches
$S_R$. This gives a finite family of paths with positive masses
$m_\gamma$ totaling $I$.

One may discard any of the paths and replace each retained path
by a contiguous subpath. For such a family let $q_e$ be the mass
using the oriented edge $e$ and write $\nabla_e h=h_j-h_i$ for
$e=(i,j)$. We always recompute $q$ for the family in question.
Discarding paths or shortening them can only decrease the
edge masses. Thus $0\le q_e\le\J_e\le C_e\nabla_e h$ on every
edge used. Multiplying by $q_e/C_e$ and summing first over edges
and then along paths gives
\begin{equation}\label{eq:energy}
 \en(q):=\sum_e\frac{q_e^2}{C_e}
      \le\sum_e q_e\nabla_e h
      =\sum_\gamma m_\gamma
       \big(h(\gamma_{\mathrm{end}})-h(\gamma_{\mathrm{start}})\big).
\end{equation}
Each edge used has only one orientation. In particular, the
energy is computed with the original $C_e$ throughout.

For paths of total mass $m$ from $o$ to $S_M$ there is also the
cutset bound
\begin{equation}\label{eq:nw}
           \en(q)\ \ge\ m^2\sum_{j=0}^{M-1}\frac1{12j+6}.
\end{equation}
This is the Nash-Williams estimate~\cite{NashWilliams1959} in the present
setting. There are $12j+6$ edges from $S_j$ to $S_{j+1}$.
For $j\ge1$ the six corners have three outward neighbors each
and the other $6j-6$ vertices have two. For $j=0$ there are six
edges. The net flux over each cut is $m$, even if a path crosses
that cut more than once. Writing $E_j$ for the edges of the cut and putting $\sigma_e=1$
for outward crossings and $\sigma_e=-1$ for inward crossings, we have
\[
 m^2=\left(\sum_{e\in E_j}\sigma_e q_e\right)^2
 \le \left(\sum_{e\in E_j} C_e\right)
      \left(\sum_{e\in E_j} q_e^2/C_e\right).
\]
Now use $C_e\le1$ and sum the resulting lower bounds over the
disjoint cuts.

\begin{proof}[Proof of Proposition~\ref{prop:high}]
Write $K=A_0\log R$. We claim that less than $I/2$ of the mass
can end below height $K$ when $R$ is large. Suppose to the
contrary that a subfamily of mass at least $I/2$ ends below $K$
for arbitrarily large $R$. The cutset bound alone gives a
logarithmic lower bound on height with a fixed coefficient.
We use it at an intermediate radius, where even a small positive
coefficient suffices to make transverse conductances small.

\smallskip
\noindent\emph{Step 1. Passage through an intermediate sphere.}
Put $M=\lfloor\sqrt R\rfloor$ and $t=\eta\log R$, where
$0<\eta<\min\{A_0,I/200\}$ is fixed. Let $m$ be the mass in this
subfamily whose first visit to $S_M$ occurs at height at most $t$.
For the paths up to these first visits, \eqref{eq:energy} and
\eqref{eq:nw} imply
\[
  m^2\sum_{j=0}^{M-1}(12j+6)^{-1}\le m(t-h(o)).
\]
The sum is $(\log R)/24+O(1)$. Hence $m\le24\eta+o(1)<I/4$.
Keeping the portions from the first visit to $S_M$ until the first
visit to $S_R$ of the other paths in the subfamily, we obtain
mass at least $I/4$ with
\begin{equation}\label{eq:suffix}
                    t<h<K,\qquad \en(q)\le IK.
\end{equation}
Here we used the strict increase of $h$ along active paths.

\smallskip
\noindent\emph{Step 2. Control of transverse steps.}
Each retained path has at most $2K/\lambda$ steps with
$\nabla_e h>\lambda/2$. For the other steps transverse to $b$,
Lemma~\ref{lem:transverse} bounds $C_e$ by $2\e^{-t/4}$.
There are $O(R^2)$ edges in the ball. By Cauchy--Schwarz, for a
constant $C_1$ independent of $R$,
\begin{align}
 \sum_{e\not\parallel b}q_e
 &\le \frac{2IK}{\lambda}
      +\en(q)^{1/2}
       \left(\sum_{\substack{e\not\parallel b,\ q_e>0\\
                            \nabla_e h\le\lambda/2}} C_e\right)^{1/2}
       \nonumber\\
 &\le C_1\big(\log R+R^{1-\eta/8}\sqrt{\log R}\big)
       =o\big(R/(\log R)^2\big).\label{eq:transmass}
\end{align}
Indeed, the sum of the small-jump conductances in the first
line is $O(R^2\e^{-t/4})=O(R^{2-\eta/4})$. The left side equals
$\sum_\gamma m_\gamma N_\gamma$, where $N_\gamma$ counts the
steps of $\gamma$ transverse to $b$.

\smallskip
\noindent\emph{Step 3. Energy in a strip.}
Choose $W=R/(\log R)^2$ so that $R/W$ grows faster than the
energy bound $IK$. By \eqref{eq:transmass},
\[
 \sum_{\gamma:\,N_\gamma>W}m_\gamma
 \le W^{-1}\sum_\gamma m_\gamma N_\gamma=o(1).
\]
After discarding these paths we retain mass at least $I/8$ for large $R$. Each remaining path starts
on $S_M$. Only transverse steps change its $a$-coordinate, by at
most one each. Thus every such path lies in
\[
              \{o+ma+nb\in B_R:\ |m|\le M+W\}.
\]
Since $M=o(W)$, the strip contains $O(RW)$ edges by
\eqref{eq:dist}. Each path has length at least $R-M$. For the
recomputed masses $\widetilde q_e$, another application of
Cauchy--Schwarz gives, with an absolute constant $C_2$,
\[
 \left(\frac I8(R-M)\right)^2
 \le\left(\sum_e\widetilde q_e\right)^2
 \le\en(\widetilde q)\sum_{e:\,\widetilde q_e>0}C_e
 \le C_2 RW\,\en(\widetilde q).
\]
This forces $\en(\widetilde q)\ge c_1(\log R)^2$ with $c_1>0$,
contradicting \eqref{eq:suffix} since $\widetilde q_e\le q_e$.

\smallskip
\noindent\emph{Choosing the edge.}
Consequently at least $I/2$ of the mass reaches height $K$.
For large $R$ one has $h(o)<K$. Mark on each such path the first
edge whose head has height at least $K$. There are at most
$6|B_R|\le42R^2$ possible marked edges. One of them carries mass
at least $I/(84R^2)$. The tail of this edge lies below $K$, so we take one
more step. At its head $v_0$ use conservation of
$\J$ on the {full} lattice, including when $v_0\in S_R$.
Some outgoing edge then has truncated current at least
$I/(504R^2)$. This proves \eqref{eq:seed}.
\end{proof}

\section{Two adjacent flowers and straight rays}\label{sec:straight}

For a single edge the height jump may be arbitrarily large.
The estimate \eqref{eq:tail} still restricts the radii on an edge
carrying substantial current. Applied to an incoming and an outgoing
edge at $A$, it leaves only two possible turns to check once we
exclude pairs on the same side of the line through $A$ and $A+a$. One would make the angle sum at $A$
too large, the other the sum at $A+a$ too small.

\subsection{A local restriction on turns}
We will use three elementary consequences of \eqref{eq:angles}.
In a triangle with central radius $r$ and petal radii $p,q$, write
$\theta$ for the central angle. Then
\begin{equation}\label{eq:local-angle}
  \theta\le 2\arctan\sqrt{p/r},\qquad
  \cot^2(\theta/2)=r/p+r/q+r^2/(pq).
\end{equation}
Thus, for $0<\xi\le1$, we have
\begin{align}
 p\le \xi r&\ \Longrightarrow\ \theta\le 2\sqrt{\xi},\nonumber\\
 \min\{p,q\}\ge r/\xi&\ \Longrightarrow\
                   \pi-\theta\le 2\sqrt{3\xi},\label{eq:largeangle}\\
 p\ge\xi r,\quad q\ge r&\ \Longrightarrow\ \theta\ge\sqrt{\xi}.
 \nonumber
\end{align}
For the last bound, $$\sin^2(\theta/2)\ge\xi/(2(1+\xi))\ge\xi/4.$$

\begin{lemma}[Turns at large height]\label{lem:turn}
Let $X,A,Y$ be consecutive vertices of a two-edge path. Suppose
\[
 \min\{h_X,h_A,h_Y\}\ge K\ge100,\qquad
        J_{XA}>\delta(K),\quad J_{AY}>\delta(K),\qquad
        \delta(K)=4\e^{-K/8}.
\]
Then $$Y-A=A-X\in\{\pm b,\pm c\}.$$
\end{lemma}

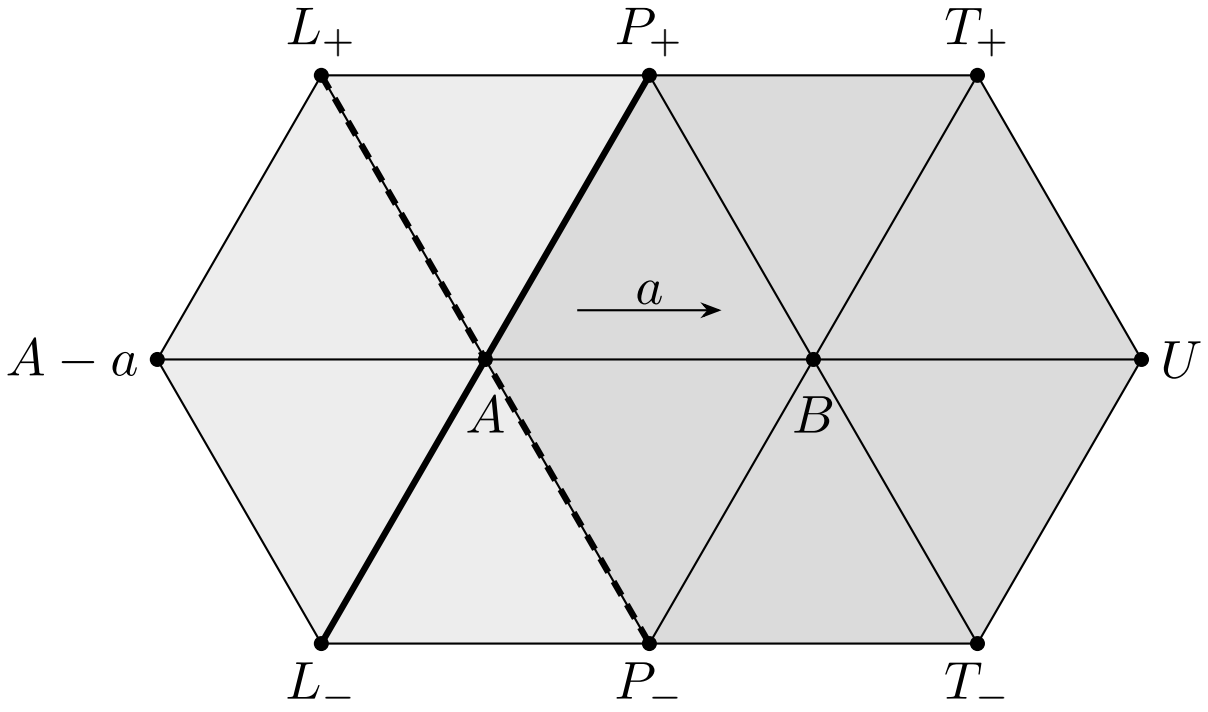
\begin{figure}[tb]
\centering
\begin{tikzpicture}[x=2.17cm,y=2.17cm,
  dot/.style={circle,fill=black,inner sep=1pt},every node/.style={font=\small}]
\coordinate (A) at (0,0); \coordinate (B) at (1,0);
\coordinate (E) at (-1,0); \coordinate (U) at (2,0);
\foreach \a/\x in {L/-.5,P/.5,T/1.5}{
 \coordinate (\a p) at (\x,{sqrt(3)/2});
 \coordinate (\a m) at (\x,{-sqrt(3)/2});
}
\fill[black!7] (E)--(Lp)--(Pp)--(B)--(Pm)--(Lm)--cycle;
\fill[black!14] (Pp)--(Tp)--(U)--(Tm)--(Pm)--(A)--cycle;
\draw[thin] (E)--(Lp)--(Pp)--(Tp)--(U)--(Tm)--(Pm)--(Lm)--cycle
 (E)--(A)--(B)--(U) (Lp)--(A)--(Lm) (Pp)--(A)--(Pm) (Pp)--(B)--(Pm)
 (Tp)--(B)--(Tm);
\draw[line width=1.2pt] (Lm)--(Pp);
\draw[line width=1.2pt,dash pattern=on 3pt off 2pt] (Lp)--(Pm);
\foreach \a in {A,B,E,U,Lp,Pp,Tp,Lm,Pm,Tm} {\node[dot] at (\a) {};}
\foreach \a in {L,P,T}{
 \node[above] at (\a p) {$\a_+$};
 \node[below] at (\a m) {$\a_-$};}
\node[below] at (0,-.055) {$A$};\node[below] at (1,-.055) {$B$};
\node[left] at (E) {$A-a$}; \node[right] at (U) {$U$};
\draw[-{Stealth[length=4pt]}] (.28,.15)--(.72,.15) node[midway,above,inner sep=1pt] {$a$};
\end{tikzpicture}
\caption{The flowers at $A$ and $B=A+a$. Translation by $a$ sends
$L_\pm$ to $P_\pm$ and $P_\pm$ to $T_\pm$. The two heavy lines
are the only possible continuations in Lemma~\ref{lem:turn}.}
\label{fig:turn}
\end{figure}

\begin{proof}
Put $M=K/4$. Rescale so that $r_A=1$, and write $r_B=\beta_0\ge\e^K$
for $B=A+a$. An edge parallel to $a$, ordered in direction $a$,
has $s_0,s_1$ equal to the heights at its ends. Such an edge is
excluded by \eqref{eq:tail}. The four other possible neighbors of
$A$ appear in the columns labelled $L$ and $P$ below. The entries
are offsets from $A$.
\[
\begin{array}{c|ccc}
 &L&P&T\\ \hline
 +& c& b&a+b\\
 -&-b&-c&2a-b
\end{array}
\]
In each row $L+a=P$ and $P+a=T$. See Figure~\ref{fig:turn}.

For either neighbor $N=X$ or $N=Y$ compute $s_0,s_1$ in the order
$A,N$, so that
\[
              s_0=\log r_N,\qquad s_1=\log(r_{N+a}/\beta_0).
\]
Since $s_1-s_0=h_N-h_A$, the incoming edge has $s_1<s_0$
and the outgoing edge has $s_1>s_0$. Since
$|J_{AN}|>4\e^{-M/2}$, \eqref{eq:tail} implies
\begin{equation}\label{eq:inout}
\begin{array}{c|ccc}
              &\text{order}&\text{bound on }s_0&\text{bound on }s_1\\ \hline
 N=X\ \text{(incoming)}&s_0>s_1&s_0>-M&s_1<M\\
 N=Y\ \text{(outgoing)}&s_0<s_1&s_0<M&s_1>-M .
\end{array}
\end{equation}
In particular, $\min\{s_0,s_1\}<M$ and $\max\{s_0,s_1\}>-M$.
The petal $P$ belongs to both flowers. Its radius relative to
the two centers distinguishes the columns. In the row containing
$N$ we have
\begin{equation}\label{eq:row}
 N=P \ \Longrightarrow\ r_P\le \beta_0\e^{-3K/4},
 \qquad
 N=L \ \Longrightarrow\ r_P\ge \e^{3K/4}.
\end{equation}
If $N=P$, either $r_P<\e^M$ or $r_T<\beta_0\e^M$.
Use $\beta_0\ge\e^K$ in the first alternative and
$r_T/r_P=\exp(h_P)\ge\e^K$ in the second. If $N=L$, either
$r_L>\e^{-M}$ or $r_P>\beta_0\e^{-M}$. Now use $r_P/r_L\ge\e^K$
or $\beta_0\ge\e^K$, respectively.

\smallskip
\noindent\emph{Exclusion of pairs in the same row.}
Suppose $X$ and $Y$ are in the same row.
They are distinct since $h_X<h_A<h_Y$. If $P$ is incoming and
$L$ outgoing, the outgoing inequality for $s_1$ in \eqref{eq:inout}
gives $r_P>\beta_0\e^{-M}$, contradicting the first bound in
\eqref{eq:row}. If $L$ is incoming and $P$ outgoing, the outgoing
inequality for $s_0$ gives $r_P<\e^M$, contradicting the second.

\smallskip
\noindent\emph{The two neighbors are $P_+$ and $P_-$.}
In the flower at $B$, the consecutive petals $P_+,A,P_-$ have
radii at most $\beta_0\e^{-3K/4}$. Each of the four angles touching these petals has at least
one such small petal. Their sum is at most $8\e^{-3K/8}$ by
\eqref{eq:largeangle}. The other two angles have
petal pairs $(T_+,U)$ and $(U,T_-)$, with $U=B+a$. In the
incoming row, \eqref{eq:inout} gives $r_T/\beta_0<\e^M$.
Thus one of these two angles is at most
\[
     2\arctan(\e^{M/2})
       =\pi-2\arctan(\e^{-M/2})\le\pi-\e^{-K/8}.
\]
The other is less than $\pi$. As $8\e^{-3K/8}<\e^{-K/8}$,
the sum is less than $2\pi$.

\smallskip
\noindent\emph{The two neighbors are $L_+$ and $L_-$.}
Now in the flower at $A$, the consecutive petals $P_+,B,P_-$
have radii at least $\e^{3K/4}$. By \eqref{eq:largeangle} the
two angles between them have sum at least
$2\pi-4\sqrt3\,\e^{-3K/8}$. In the incoming row
$r_L>\e^{-M}$ by \eqref{eq:inout}. Since $r_P\ge1$, the additional
angle between $L$ and $P$ is at least $\e^{-K/8}$. This makes the
sum greater than $2\pi$.

Both angle contradictions use \eqref{eq:flat}. The remaining
pairs are $\{L_-,P_+\}$ and $\{L_+,P_-\}$. In each case the
neighbors are opposite at $A$.
\end{proof}

\subsection{Continuation along one ray}
We apply the local lemma to the original current $J$ but propagate
a lower bound for the particular truncated current $\J$ chosen in
\eqref{eq:clipped}.

\begin{proposition}\label{prop:ray}
Under \eqref{eq:hyp} there are a vertex $v_0$, a direction
$d\in\{\pm b,\pm c\}$ and constants $K\ge100$, $0<q\le1$ with
$\e^{-K/8}\le q^2/1000$ such that $v_n=v_0+nd$ satisfies
\begin{equation}\label{eq:ray}
       \J_{v_n v_{n+1}}\ge q/2,\qquad h(v_n)\ge K+nq/2,
                         \quad n\ge0.
\end{equation}
\end{proposition}
\begin{proof}
If an edge carries truncated current at least $q/2$, the height
increases by at least $q/2$ across it. At this rate of increase,
starting at height $K$, the sum of the bounds for losses to turns is
$O(\e^{-K/8}/q)$. We therefore choose the initial edge so that
$\e^{-K/8}$ is small compared with $q^2$.

Take $A_0=64$ in Proposition~\ref{prop:high} and set
$K=64\log R$, $q=c_0R^{-2}$. Fix a single $R$ large enough that
$K\ge100$, $q\le1$ and $\e^{-K/8}=R^{-8}\le q^2/1000$.
Use the edge in \eqref{eq:seed} and put $d=v_1-v_0$.
The direction cannot be parallel to $a$ by \eqref{eq:tail} and
$\J_{v_0v_1}\ge q$. Define $k_n=K+nq/2$. The total error allowed
in the induction below is
\begin{equation}\label{eq:sumloss}
   6\sum_{n\ge0}\delta(k_n)
   =\frac{24\e^{-K/8}}{1-\e^{-q/16}}
   \le 24\e^{-K/8}(1+16/q)
   \le \frac{408}{1000}q<q/2 .
\end{equation}
We used $(1-\e^{-s})^{-1}\le1+1/s$ for $s>0$.

We prove inductively that the edge $v_n\to v_{n+1}$ carries
truncated current at least $q-6\sum_{\ell<n}\delta(k_\ell)$ and
that $h(v_n)\ge k_n$. This holds at $n=0$. If it holds at $n$,
then \eqref{eq:active}, $C\le1$ and \eqref{eq:sumloss} give
$$h(v_{n+1})\ge k_n+q/2=k_{n+1}.$$ Every active edge out of
$v_{n+1}$ ends at a still greater height. The incoming original
current exceeds $\delta(k_n)$, so by Lemma~\ref{lem:turn} each
active edge out of $v_{n+1}$ other than the straight continuation
has original current at most $\delta(k_n)$. The same upper bound
holds for its truncated current. The total outgoing truncated current equals the total incoming
truncated current, which is at least $\J_{v_n v_{n+1}}$.
Subtracting the contributions of all possible turns leaves at
least
\[
        \J_{v_n v_{n+1}}-6\delta(k_n)>0
\]
on the straight continuation. This proves the induction and
\eqref{eq:ray}.
\end{proof}

\section{Extremal increments and rigidity}\label{sec:extreme}

\subsection{From current to angle increments}
A straight ray can point in either direction along its axis.
Write $d=\varepsilon w$ with $w=b$ or $c$. The increment in
direction $w$ approaches $\pi$ for both signs of $\varepsilon$.
We need this at every fixed translate of the ray, since the faces
beside it enter the definition of the truncated current.

\begin{lemma}\label{lem:limit}
Suppose \eqref{eq:ray} holds with $d=\varepsilon w$,
$w\in\{b,c\}$ and $\varepsilon\in\{-1,1\}$. For every fixed
$x\in\M$,
\begin{equation}\label{eq:limit}
 \psi(x+nd)=\varepsilon\pi n+O_x(1),\qquad
 H_w(x+nd)\longrightarrow\pi .
\end{equation}
\end{lemma}
\begin{proof}
Write the endpoints of the $n$th edge as $A,A+w$ in that order,
regardless of the sign of $\varepsilon$. Put $k=K+nq/2$.
Both heights are at least $k$ and $|J_{A,A+w}|\ge q/2$.
Use the configuration in \eqref{eq:labels} based at $A$.

If $w=b$, then $A+w=P$. If $r_P/r_B\ge\e^{-k/2}$, then
\[
        r_P/r_A\ge\e^{k/2},\qquad r_T/r_B\ge\e^{k/2},
\]
since $r_B/r_A,r_T/r_P\ge\e^k$. Applied to $AP$,
\eqref{eq:tail} gives $$|J_{AP}|\le4\e^{-k/4}<q/2,$$ a contradiction.
Thus $r_P/r_B<\e^{-k/2}$ and $r_P/r_T\le\e^{-k}$.
At $P$ in $D$ both petals have radius at least $\e^{k/2}r_P$.
At $B$ in $F$ the petal $A$ has radius at most $\e^{-k}r_B$.
Thus \eqref{eq:Hb} and \eqref{eq:largeangle} give
\[
 0<\pi-H_b(\midpt{A}{B})
     =\pi-\theta_P^D+\theta_B^F
     \le 2\sqrt3\,\e^{-k/4}+2\e^{-k/2}.
\]

If $w=c$, then $A+w=L$. If $r_P/r_A\le\e^{k/2}$, then
\[
        r_L/r_A\le\e^{-k/2},\qquad r_P/r_B\le\e^{-k/2},
\]
since $r_P/r_L,r_B/r_A\ge\e^k$. Now \eqref{eq:tail}
contradicts the lower bound on $|J_{AL}|$. Thus
$r_P/r_A>\e^{k/2}$. At $A$ in $F$ both petals have radius at least $\e^{k/2}r_A$,
whereas at $P$ in $G$ the petal $A$ has radius less than
$\e^{-k/2}r_P$. By \eqref{eq:Hc} and \eqref{eq:largeangle},
\[
 0<\pi-H_c(\midpt{A}{B})
     =\pi-\theta_A^F+\theta_P^G
     \le 2\sqrt3\,\e^{-k/4}+2\e^{-k/4}.
\]
In both cases we used $\e^{-K/8}\le q^2/1000$ and $0<q\le1$.

Let $x_n=\midpt{v_n}{v_n+a}$. For $\varepsilon=1$ the increment
$\psi(x_{n+1})-\psi(x_n)$ is $H_w(x_n)$, and for $\varepsilon=-1$
it is $-H_w(x_{n+1})$. The two estimates above say precisely that
\[
       0<\pi-\varepsilon\big(\psi(x_{n+1})-\psi(x_n)\big)
                        \le (2\sqrt3+2)\e^{-(K+nq/2)/4}.
\]
The right side is summable for this fixed $q>0$. Summation proves
the first assertion at $x=x_0$. For any other fixed $x$, translate
a finite medial path from $x_0$ to $x$ by $nd$. Each increment of
$\psi$ on this path is bounded by $2\pi/3$ in absolute value.
This proves the first assertion for $x$.

To pass from bounded error to convergence of the increments,
sum their deficits from $\pi$. For each fixed $x$,
\[
 \sum_{n=0}^{N-1}
 \left[\pi-\varepsilon\big(\psi(x+(n+1)d)-\psi(x+nd)\big)\right]
 =N\pi-\varepsilon\big(\psi(x+Nd)-\psi(x)\big)=O_x(1).
\]
Every summand is positive by \eqref{eq:lip}, so it tends to zero.
For the negative sign this yields $$H_w(x+(n+1)d)\to\pi,$$ which proves the result.
\end{proof}

\subsection{Excluding the second axis}
The estimate for $\psi$ alone allows either axis. To decide between
them we return to the normalization \eqref{eq:Z} of the stream
function.

\begin{proposition}[Direction of the ray]\label{prop:rotate}
Suppose $u$ is not affine. If $H_e$ is positive at some midpoint
for a direction $e\in\D$, then there is a sign $\varepsilon$
such that, with $w=\rot e$, every fixed $x\in\M$ satisfies
\[
   \psi(x+\varepsilon n w)=\varepsilon\pi n+O_x(1),
   \qquad H_w(x+\varepsilon n w)\longrightarrow\pi .
\]
\end{proposition}
\begin{proof}
Rotate the coordinates so that $e=a$. The construction of $\psi$
uses only the orientation and the face angles, so such a change
of coordinates preserves its increments. We have \eqref{eq:hyp}.
By Proposition~\ref{prop:ray} and Lemma~\ref{lem:limit} it suffices
to exclude the case $d=\varepsilon c$.

Suppose this case occurs. Since $b=a+c$ we have
$$H_a(x)=H_b(x)-H_c(x+a).$$ By \eqref{eq:lip} and \eqref{eq:limit},
\begin{equation}\label{eq:limsup}
               \limsup_{n\to\infty}H_a(x+nd)\le0,
                         \qquad x\in\M.
\end{equation}
For every fixed vertex $v$ apply \eqref{eq:Hc} at $A=v+nd$.
The convergence $H_c(\midpt{A}{B})\to\pi$ forces
$\theta_A^F\to\pi$. By \eqref{eq:local-angle},
$r_B/r_A\to\infty$. In other words,
\begin{equation}\label{eq:allheights}
                  h(v+nd)\longrightarrow+\infty,
                             \qquad v\in\Lambda.
\end{equation}
In particular, this divergence holds at the two endpoints of
the edge parallel to $a$ in each face beside the ray.

Fix a face $f$ and take its edge parallel to $a$. When that edge
is ordered in direction $a$, its two logarithmic ratios $s_0,s_1$
are the values of $h$ at its endpoints. Thus on the corresponding
edge of $f+nd$ both tend to $+\infty$ by \eqref{eq:allheights}.
Equation~\eqref{eq:tail} shows that the current tends to zero.
Each single-face contribution has absolute value at most that
of the whole current. Using this edge in \eqref{eq:Z}, with the
orientation prescribed there, we deduce from \eqref{eq:limsup}
that
\[
                      \limsup_{n\to\infty} Z(f+nd)\le0 .
\]
Apply this to the two faces incident to $v_0v_1$. Their translates
are precisely the faces incident to $v_n v_{n+1}$. Since $\lambda>0$, the limsup bound puts both face values
strictly below $\lambda$ for all sufficiently large $n$.
Both truncated values then vanish, so $\J_{v_n v_{n+1}}=0$ by
\eqref{eq:clipped}. This contradicts \eqref{eq:ray}. Hence $w=b$,
as desired.
\end{proof}

\subsection{Comparison on lattice hexagons}
\begin{proof}[Proof of Theorem~\ref{thm:main}]
Assume $u$ is not affine. By Lemma~\ref{lem:medial}, $H_a$ does
not vanish identically. Since $H_{-a}(x+a)=-H_a(x)$, there is
a direction $e$ for which $H_e$ takes a positive value. By
Proposition~\ref{prop:rotate}, $H_{\rot e}$ tends to $\pi$ along
the ray given by that proposition.
In particular it is positive somewhere, so we can apply the
proposition again with $\rot e$ in place of $e$. Iterating, we obtain for every $w\in\D$ a sign
$\varepsilon_w$ such that for one fixed midpoint $x_0$,
\begin{equation}\label{eq:six}
       \psi(x_0+\varepsilon_w n w)=\varepsilon_w\pi n+O(1).
\end{equation}
There are only six directions, so the bounds in \eqref{eq:six}
may be taken uniform in $w$.

If $\varepsilon_w\ne\varepsilon_{-w}$, the two estimates refer to
the same points and have opposite leading terms. Hence
$\varepsilon_w=\varepsilon_{-w}$, and on either end of the axis
parallel to $w$ the leading term is $\varepsilon_w\pi n$.
Indeed, if the common sign is negative, the estimate at
$x_0+nw$ comes from \eqref{eq:six} with direction $-w$.
For adjacent directions $w,w'\in\D$, the vector $w-w'$ is a unit
lattice vector. By \eqref{eq:lip},
\[
   |\psi(x_0+nw)-\psi(x_0+nw')|\le\pi n .
\]
Opposite signs would make this difference $2\pi n+O(1)$ in
absolute value. Thus all six signs coincide, say with $\sigma\in\{-1,1\}$.

Every vertex on the lattice sphere $S_n(0)$ is within
$\lfloor n/2\rfloor$ steps along that sphere of one of the six
corners $nw$. Applying \eqref{eq:lip} once more, we find
\[
        \min_{v\in S_n(0)}\sigma\psi(x_0+v)
                              \ge \tfrac12\pi n-O(1).
\]
There are three translation classes of midpoints. Representatives
of the other two are joined to $x_0$ by fixed finite medial paths,
whose translates have uniformly bounded total increment. It
follows that $\sigma\psi$ tends to $+\infty$ off finite subsets
of $\M$. It therefore attains a minimum. Positive conductances
and connectedness in Lemma~\ref{lem:medial} force it to be constant, which gives
a contradiction. This proves the asserted affineness. The converse
and uniqueness were established in \sect{sec:geometry}.
\end{proof}

\par\medskip
\noindent\textbf{Acknowledgements.}
B. Hua is supported by NSFC grant no.~12371056. P. Zhou was supported in part by the European Union
(ERC, GeoFEM, 101164551). Views and opinions expressed are however those
of the authors only and do not necessarily reflect those of the European Union or the European Research Council. Neither the European Union nor the granting authority can be held responsible for them.

\par\medskip
\noindent\textbf{Statement of AI Use.}
ChatGPT (OpenAI) was used under the direction of the authors to assist with exploring relevant research topics, English-language editing, and LaTeX formatting. The authors developed the mathematical ideas and results and take full responsibility for the content of the manuscript.

\bibliographystyle{plain}
\bibliography{reference}

@article{NashWilliams1959,
  author  = {Nash-Williams, C. St. J. A.},
  title   = {Random walk and electric currents in networks},
  journal = {Proc. Cambridge Philos. Soc.},
  volume  = {55},
  number  = {2},
  pages   = {181--194},
  year    = {1959},
  doi     = {10.1017/S0305004100033879}
}

@article{Stephenson2025,
  title   = {A discrete {Schwarzian} derivative via circle packing},
  author  = {K. Stephenson},
  journal = {arXiv preprint arXiv:2503.06334},
  year    = {2025}
}

@article{doyl_study2,
    author = {Emch, A.},
    title = {Mathematics and engineering in nature},
    journal = {Popular Science Monthly},
    year = {1911}
}

@article{thurston1980geometry,
  title={The Geometry and Topology of Three-Manifolds},
  author={Thurston, W. P.},
  journal={\href{http://www.msri.org/gt3m}{http://www.msri.org/gt3m}},
  year={1980}
}

@article {Rodin_Sullivan,
    AUTHOR = {Rodin, B. and Sullivan, D.},
     TITLE = {The convergence of circle packings to the {R}iemann mapping},
   JOURNAL = {J. Differential Geom.},
  FJOURNAL = {Journal of Differential Geometry},
    VOLUME = {26},
      YEAR = {1987},
    NUMBER = {2},
     PAGES = {349--360},
      ISSN = {0022-040X,1945-743X},
   MRCLASS = {30C35 (05B40 11H31 52A45 57N05)},
  MRNUMBER = {906396},
       URL = {http://projecteuclid.org/euclid.jdg/1214441375},
}

@article {He,
    AUTHOR = {He, Z.-X.},
     TITLE = {Rigidity of infinite disk patterns},
   JOURNAL = {Ann. of Math. (2)},
  FJOURNAL = {Annals of Mathematics. Second Series},
    VOLUME = {149},
      YEAR = {1999},
    NUMBER = {1},
     PAGES = {1--33},
      ISSN = {0003-486X,1939-8980},
   MRCLASS = {30F20 (30C25 52C25 52C26)},
  MRNUMBER = {1680531},
MRREVIEWER = {Kenneth\ Stephenson},
       DOI = {10.2307/121018},
       URL = {https://doi.org/10.2307/121018},
}

@article{Doyle_spirals,
  title={The rigidity of Doyle circle packings on the infinite
 hexagonal triangulation},
  author={Hua, B. and Zhou, P.},
  journal={arXiv preprint arXiv:2404.11258},
  year={2024}
}

@article {Schramm_oded,
    AUTHOR = {Schramm, O.},
     TITLE = {Rigidity of infinite (circle) packings},
   JOURNAL = {J. Amer. Math. Soc.},
  FJOURNAL = {Journal of the American Mathematical Society},
    VOLUME = {4},
      YEAR = {1991},
    NUMBER = {1},
     PAGES = {127--149},
      ISSN = {0894-0347,1088-6834},
   MRCLASS = {52C15 (30C65)},
  MRNUMBER = {1076089},
MRREVIEWER = {B\'{e}la\ Uhrin},
       DOI = {10.2307/2939257},
       URL = {https://doi.org/10.2307/2939257},
}

@article {bobenko1,
    AUTHOR = {Bobenko, A. I. and Hoffmann, T.},
     TITLE = {Conformally symmetric circle packings: a generalization of
              {D}oyle's spirals},
   JOURNAL = {Experiment. Math.},
  FJOURNAL = {Experimental Mathematics},
    VOLUME = {10},
      YEAR = {2001},
    NUMBER = {1},
     PAGES = {141--150},
      ISSN = {1058-6458,1944-950X},
   MRCLASS = {52C26},
  MRNUMBER = {1822860},
       URL = {http://projecteuclid.org/euclid.em/999188429},
}

@article {circlepattern_square,
    AUTHOR = {Schramm, O.},
     TITLE = {Circle patterns with the combinatorics of the square grid},
   JOURNAL = {Duke Math. J.},
  FJOURNAL = {Duke Mathematical Journal},
    VOLUME = {86},
      YEAR = {1997},
    NUMBER = {2},
     PAGES = {347--389},
      ISSN = {0012-7094,1547-7398},
   MRCLASS = {30G25 (05B40 30D99 52C15)},
  MRNUMBER = {1430437},
MRREVIEWER = {Philip\ L.\ Bowers},
       DOI = {10.1215/S0012-7094-97-08611-7},
       URL = {https://doi.org/10.1215/S0012-7094-97-08611-7},
}

@article {Rodin93,
    AUTHOR = {Callahan, K. and Rodin, B.},
     TITLE = {Circle packing immersions form regularly exhaustible surfaces},
   JOURNAL = {Complex Variables Theory Appl.},
  FJOURNAL = {Complex Variables. Theory and Application. An International
              Journal},
    VOLUME = {21},
      YEAR = {1993},
    NUMBER = {3-4},
     PAGES = {171--177},
      ISSN = {0278-1077,1563-5066},
   MRCLASS = {30D35 (52C15)},
  MRNUMBER = {1276573},
MRREVIEWER = {Oded\ Schramm},
       DOI = {10.1080/17476939308814626},
       URL = {https://doi.org/10.1080/17476939308814626},
}

@article {Stephenson_D,
    AUTHOR = {Beardon, A. F. and Dubejko, T. and Stephenson, K.},
     TITLE = {Spiral hexagonal circle packings in the plane},
   JOURNAL = {Geom. Dedicata},
  FJOURNAL = {Geometriae Dedicata},
    VOLUME = {49},
      YEAR = {1994},
    NUMBER = {1},
     PAGES = {39--70},
      ISSN = {0046-5755,1572-9168},
   MRCLASS = {52C15 (30C99)},
  MRNUMBER = {1261573},
MRREVIEWER = {Oded\ Schramm},
       DOI = {10.1007/BF01263534},
       URL = {https://doi.org/10.1007/BF01263534},
}

@article {MR1638772,
    AUTHOR = {He, Z.-X. and Schramm, O.},
     TITLE = {The {$C^\infty$}-convergence of hexagonal disk packings to the
              {R}iemann map},
   JOURNAL = {Acta Math.},
  FJOURNAL = {Acta Mathematica},
    VOLUME = {180},
      YEAR = {1998},
    NUMBER = {2},
     PAGES = {219--245},
      ISSN = {0001-5962,1871-2509},
   MRCLASS = {52C15 (30C20 30E10 39A12)},
  MRNUMBER = {1638772},
MRREVIEWER = {Fr\'{e}d\'{e}ric\ Math\'{e}us},
       DOI = {10.1007/BF02392900},
       URL = {https://doi.org/10.1007/BF02392900},
}

@inproceedings{spielman1996disk,
  title={Disk packings and planar separators},
  author={Spielman, D. A. and Teng, S.},
  booktitle={Proceedings of the twelfth annual symposium on Computational geometry},
  pages={349--358},
  year={1996}
}

@article{lovasz1999geometric,
  title={Geometric representations of graphs},
  author={Lov{\'a}sz, L. and Vesztergombi, K.},
  journal={Paul Erdos and his Mathematics},
  volume={2},
  year={1999}
}

@article {MR1438463,
    AUTHOR = {Miller, G. L. and Teng, S.-H and Thurston, W.P. and
              Vavasis, S. A.},
     TITLE = {Separators for sphere-packings and nearest neighbor graphs},
   JOURNAL = {J. ACM},
  FJOURNAL = {Journal of the ACM},
    VOLUME = {44},
      YEAR = {1997},
    NUMBER = {1},
     PAGES = {1--29},
      ISSN = {0004-5411,1557-735X},
   MRCLASS = {52C17 (05C10 52B55 68U05)},
  MRNUMBER = {1438463},
MRREVIEWER = {Rade\ \v{Z}ivaljevi\'{c}},
       DOI = {10.1145/256292.256294},
       URL = {https://doi.org/10.1145/256292.256294},
}

@article {MR1781842,
    AUTHOR = {Jonasson, J. and Schramm, O.},
     TITLE = {On the cover time of planar graphs},
   JOURNAL = {Electron. Comm. Probab.},
  FJOURNAL = {Electronic Communications in Probability},
    VOLUME = {5},
      YEAR = {2000},
     PAGES = {85--90},
      ISSN = {1083-589X},
   MRCLASS = {60J10 (05C85 52C15 60G50)},
  MRNUMBER = {1781842},
MRREVIEWER = {Robert\ P.\ Dobrow},
       DOI = {10.1214/ECP.v5-1022},
       URL = {https://doi.org/10.1214/ECP.v5-1022},
}

@book {MR3970273,
    AUTHOR = {Nachmias, A.},
     TITLE = {Planar maps, random walks and circle packing},
    SERIES = {Lecture Notes in Mathematics},
    VOLUME = {2243},
      NOTE = {\'{E}cole d'\'{e}t\'{e} de probabilit\'{e}s de Saint-Flour
              XLVIII---2018,
              \'{E}cole d'\'{E}t\'{e} de Probabilit\'{e}s de Saint-Flour.
              [Saint-Flour Probability Summer School]},
 PUBLISHER = {Springer, Cham},
      YEAR = {2020},
     PAGES = {xii+118},
      ISBN = {978-3-030-27967-7; 978-3-030-27968-4},
   MRCLASS = {60C05 (05C10 05C81 52C26 60D05 82B41)},
  MRNUMBER = {3970273},
MRREVIEWER = {Nicolas\ Curien},
       DOI = {10.1007/978-3-030-27968-4},
       URL = {https://doi.org/10.1007/978-3-030-27968-4},
}

@article {MR3010812,
    AUTHOR = {Gurel-Gurevich, O. and Nachmias, A.},
     TITLE = {Recurrence of planar graph limits},
   JOURNAL = {Ann. of Math. (2)},
  FJOURNAL = {Annals of Mathematics. Second Series},
    VOLUME = {177},
      YEAR = {2013},
    NUMBER = {2},
     PAGES = {761--781},
      ISSN = {0003-486X,1939-8980},
   MRCLASS = {60F05 (05C10 05C81 60D05)},
  MRNUMBER = {3010812},
MRREVIEWER = {Michele\ Zito},
       DOI = {10.4007/annals.2013.177.2.10},
       URL = {https://doi.org/10.4007/annals.2013.177.2.10},
}

@article {MR1419007,
    AUTHOR = {Benjamini, I. and Schramm, O.},
     TITLE = {Harmonic functions on planar and almost planar graphs and
              manifolds, via circle packings},
   JOURNAL = {Invent. Math.},
  FJOURNAL = {Inventiones Mathematicae},
    VOLUME = {126},
      YEAR = {1996},
    NUMBER = {3},
     PAGES = {565--587},
      ISSN = {0020-9910,1432-1297},
   MRCLASS = {31C20 (30F20 52C15)},
  MRNUMBER = {1419007},
MRREVIEWER = {Sam\ Northshield},
       DOI = {10.1007/s002220050109},
       URL = {https://doi.org/10.1007/s002220050109},
}

@article {MR1207210,
    AUTHOR = {He, Z. and Schramm, O.},
     TITLE = {Fixed points, {K}oebe uniformization and circle packings},
   JOURNAL = {Ann. of Math. (2)},
  FJOURNAL = {Annals of Mathematics. Second Series},
    VOLUME = {137},
      YEAR = {1993},
    NUMBER = {2},
     PAGES = {369--406},
      ISSN = {0003-486X,1939-8980},
   MRCLASS = {30C35 (30C80 30F45 52C15)},
  MRNUMBER = {1207210},
MRREVIEWER = {Kenneth\ Stephenson},
       DOI = {10.2307/2946541},
       URL = {https://doi.org/10.2307/2946541},
}

@article {MR1395721,
    AUTHOR = {He, Z. and Schramm, O.},
     TITLE = {On the convergence of circle packings to the {R}iemann map},
   JOURNAL = {Invent. Math.},
  FJOURNAL = {Inventiones Mathematicae},
    VOLUME = {125},
      YEAR = {1996},
    NUMBER = {2},
     PAGES = {285--305},
      ISSN = {0020-9910,1432-1297},
   MRCLASS = {30C35 (52C15)},
  MRNUMBER = {1395721},
MRREVIEWER = {Kenneth\ Stephenson},
       DOI = {10.1007/s002220050076},
       URL = {https://doi.org/10.1007/s002220050076},
}

@book {MR2963949,
    AUTHOR = {Brilleslyper, M. A. and Dorff, M. J. and McDougall,
              J. M. and Rolf, J. S. and Schaubroeck, L. E. and
              Stankewitz, Ri. L. and Stephenson, K.},
     TITLE = {Explorations in complex analysis},
    SERIES = {Classroom Resource Materials Series},
 PUBLISHER = {Mathematical Association of America, Washington, DC},
      YEAR = {2012},
     PAGES = {xviii+373},
      ISBN = {978-0-88385-778-6; 978-1-61444-108-3},
   MRCLASS = {30-01},
  MRNUMBER = {2963949},
}

@book {Stephenson_intro,
    AUTHOR = {Stephenson, K.},
     TITLE = {Introduction to circle packing},
      NOTE = {The theory of discrete analytic functions},
 PUBLISHER = {Cambridge University Press, Cambridge},
      YEAR = {2005},
     PAGES = {xii+356},
      ISBN = {978-0-521-82356-2; 0-521-82356-0},
   MRCLASS = {52C26 (30G25)},
  MRNUMBER = {2131318},
MRREVIEWER = {Fr\'ed\'eric\ Math\'eus},
}

\end{document}